\documentclass[11pt,a4paper]{article}
\usepackage[T1]{fontenc}
\usepackage[utf8]{inputenc}
\usepackage{lmodern}
\usepackage[textwidth=157mm,textheight=240mm,centering]{geometry}
\usepackage{amsmath,amsthm,amssymb,microtype,cite,xcolor}
\definecolor{ink}{RGB}{20,62,100}
\usepackage[colorlinks=true,allcolors=ink,bookmarksnumbered=true,pdfencoding=auto,psdextra]{hyperref}
\hypersetup{pdftitle={Brouwer's conjecture on vertex connectivity in association schemes},pdfauthor={Wenqian Zhang and Guang Li},pdfkeywords={vertex connectivity, association scheme, vertex cut}}
\newtheorem{theorem}{Theorem}
\newcommand{\doi}[1]{\href{https://doi.org/#1}{doi:\nolinkurl{#1}}}
\newcommand{\ax}[1]{\href{https://arxiv.org/abs/#1}{arXiv:#1}}
\newcommand{\tr}{\operatorname{tr}}
\newcommand{\one}{\mathbf{1}}
\newcommand{\T}{^{\mathsf T}}
\newcommand{\W}{\mathcal W}
\begin{document}
\begin{center}
{\LARGE\bfseries Brouwer's conjecture on the vertex connectivity of graphs from association schemes\par}
\vspace{14pt}
{\large Guang Li\textsuperscript{a} \quad and \quad Wenqian Zhang\textsuperscript{a,*}\par}
\vspace{5pt}
{\small \textsuperscript{a}School of Mathematics and Statistics, Shandong University of Technology\\
Zibo, Shandong 255000, P.R. China\par}
\end{center}
\begingroup\renewcommand{\thefootnote}{\fnsymbol{footnote}}\footnotetext[1]{Corresponding author. E-mail addresses\enspace  \href{mailto:lig@sdut.edu.cn}{\texttt{lig@sdut.edu.cn}} (G. Li), \href{mailto:zhangwq@pku.edu.cn}{\texttt{zhangwq@pku.edu.cn}} (W.Q. Zhang).}\endgroup

\begin{abstract}
In 1996, Brouwer conjectured that the vertex connectivity of a connected regular graph arising from an association scheme equals its degree. This conjecture was confirmed for several kinds of such graphs. In this paper, we completely resolve this conjecture.

\end{abstract}

\section{Introduction}

All graphs considered here are finite, simple and undirected. For a graph $G$, let $V(G)$ and $E(G)$ denote the vertex set and edge set of $G$, respectively. A \emph{vertex cut} of a connected graph $G$ is a set $S\subseteq V(G)$ such that $G-S$ has at least two nonempty components. The \emph{vertex connectivity} $\kappa(G)$ is the minimum size of a vertex cut. For $x\in V(G)$, let $N(x)$ denote the set of neighbours of $x$ in $G$. For the complete graph of order $n$, let $\kappa(K_n)=n-1$ with the convention. 

Let $G$ be a connected noncomplete $d$-regular graph. How many vertices must be deleted to disconnect $G$?  Observe that deleting the $d$ neighbours of a vertex isolates it, thus $\kappa(G)\leq d$. Are there fewer than $d$ vertices of $G$ whose deletion induces a non-connected graph?

Mader~\cite{Mader} and Watkins~\cite{Watkins} proved independently that the vertex connectivity of a connected edge-transitive graph equals its minimum degree. The method to study the vertex connectivity of graphs from association schemes is usually different. The detailed concept of such graphs will be introduced in Section \ref{pairs}. Many classes of regular graphs arise from association schemes.  

In 1981, Godsil~\cite{Godsil} conjectured that the edge connectivity of a connected regular graph arising from an association scheme equals its degree. In 1985, Brouwer and Mesner~\cite{BM} proved the corresponding equality for vertex connectivity in connected strongly regular graphs. In 1996, Brouwer~\cite[p.~38]{Brouwer} proposed the vertex analogue of Godsil's conjecture for regular graphs from association schemes.

Evdokimov and Ponomarenko~\cite[Theorem~1]{EP} proved Brouwer's conjecture in 2004 under the hypothesis that the scheme is $d$-closed, where $d$ is the degree of the relation. In 2009, Brouwer and Koolen~\cite{BK} settled the case of distance-regular graphs. For more results on this direction, one may refer to the articles~\cite{KN,McG,KM}.

Recently, Sun, Yang and Xu~\cite[Theorem~1.5]{SYX}  proved Godsil's conjecture and returned to the vertex problem in their concluding remarks. In this paper, we completely settle Brouwer's conjecture.

\begin{theorem}[Brouwer's conjecture, 1996]\label{main}
Let $G$ be a connected $d$-regular graph from an association scheme. Then $\kappa(G)=d$.
\end{theorem}

The rest of the paper is organized as follows. In Section 2, we will introduce some elementary notations and facts on association schemes. In Section 3,  we give the proof of Theorem \ref{main}.

\section{Elementary facts on association schemes}\label{pairs}

Let $V$ denote a set of size $n$. An \emph{association scheme} on $V$ is a partition of $V\times V$ into nonempty relations $R_0,\ldots,R_m$, called \emph{basis relations}, with the following properties. The diagonal is $R_0$. For each $i$ there is an index $i^*$ such that
\[
 R_{i^*}=R_i\T=\{(z,x):(x,z)\in R_i\}.
\]
For each $i,j,h$ there is an \emph{intersection number} $p_{ij}^h$ such that
\[
  |\{z\in V:(x,z)\in R_i,\ (z,w)\in R_j\}|=p_{ij}^h
             \qquad\text{whenever }(x,w)\in R_h .
\]

Set $R_i(x)=\{z:(x,z)\in R_i\}$ for any $0\leq i\leq m$. We see that $|R_i(x)|=p_{i\,i^*}^0$ is independent of $x$, by letting $w=x$ and $j=i^*$ in the above. Denote this number by $v_i$. It is positive since $R_i$ is nonempty. By transposing all pairs, we see
\begin{equation}\label{transpose}
  (i^*)^*=i,\qquad nv_i=|R_i|=|R_{i^*}|=nv_{i^*}.
\end{equation}

 Number the relations if necessary. Let $G$ be the graph whose ordered edges are the pairs in $\bigcup_{i\in I_G}R_i$, where $I_G=\{1,1^*\}$. Note that the set $I_G$ may have just one element when $1=1^*$. Clearly, for $x\in V$, $N(x)$ is the disjoint union of the $R_i(x)$ for $i\in I_G$. Moreover, $G$ is regular of degree $d=\sum_{i\in I_G}v_i$.

\section{Proof of Theorem~\ref{main}}\label{proof}

We use the notations in Section \ref{pairs}. Let $V$ denote the vertex set of $G$ with size $n$. The basis relations of the association scheme on $V$ are $R_0,\ldots,R_m$. Number the relations so that the ordered edges of $G$ are the pairs in $\bigcup_{i\in I_G}R_i$, where $I_G=\{1,1^*\}$. Recall that $N(x)$ is the disjoint union of the $R_i(x)$ for $i\in I_G$, and $d=\sum_{i\in I_G}v_i$.

\medskip

Now we give the proof of Theorem~\ref{main}.

\medskip

Proof of Theorem~\ref{main}. If $G$ is complete, then $\kappa(G)=n-1=d$ by convention. We may therefore assume that $G$ is non-complete. Then $N(x)$ is a cut for every $x$, implying
\begin{equation}\label{upper}
                        \kappa:=\kappa(G)\le d.
\end{equation}

Fix a minimum vertex cut $S$ of size $\kappa$. Let $A$ be the vertex set of one component of $G-S$, and let $B=V\setminus(A\cup S)$. Since $G-S$ is disconnected, $A$ and $B$ are nonempty. We do not require $B$ to be connected. Note that there are no edges between $A$ and $B$.   Set $a=|A|$ and $b=|B|$. Thus, $a+b=n-\kappa$.

For each $0\leq i\leq m$, there are $av_i$ pairs in $R_i$ whose first entry belongs to $A$. Let $\alpha_i$ and $\beta_i$ be the proportions of these pairs whose second entries lie in $A$ and $B$, respectively. Thus,
\begin{align}
 \alpha_i&=\frac{|R_i\cap(A\times A)|}{av_i}
       =\frac1a\sum_{x\in A}\frac{|R_i(x)\cap A|}{v_i},\label{alpha}\\
 \beta_i&=\frac{|R_i\cap(A\times B)|}{av_i}
       =\frac1a\sum_{x\in A}\frac{|R_i(x)\cap B|}{v_i}.\label{beta}
\end{align}
For any $(y,z)\in R_i$, define $\alpha(y,z)=\alpha_i$ and $\beta(y,z)=\beta_i$.
In particular, for every $y\in V$,
\begin{equation}\label{sum}
 \sum_{z\in V}\beta(y,z)
 =\sum_{i=0}^m v_i\beta_i
 =\frac1a\sum_{i=0}^m |R_i\cap(A\times B)|
 =\frac{ab}{a}=b .
\end{equation}
The last count uses the fact that the relations partition all ordered pairs.

Now we prove
\begin{equation}\label{special}
      \alpha_0=1,\qquad
      \alpha_i=\frac{2|E(G[A])|}{ad}<1 \qquad (i\in I_G),
\end{equation}
where $G[A]$ is the subgraph induced by $A$. In fact, the diagonal assertion follows from $R_0(x)=\{x\}$. For the second assertion, transposition maps $R_i\cap(A\times A)$ bijectively to $R_{i^*}\cap(A\times A)$. We see $\alpha_i=\alpha_{i^*}$ by~\eqref{transpose}. In particular, the $\alpha_i$ have a common value on $I_G$. Counting the ordered edges inside $A$, we obtain 
\[
     2|E(G[A])|=\sum_{j\in I_G}av_j\alpha_j=ad\alpha_i
                     \qquad (i\in I_G).
\]
Since $A$ is a nonempty proper subset of the connected graph $G$, some edge leaves $A$. Thus, fewer than $ad$ ordered edges are inside $A$.

Let $y,w,z\in V$, where either $w=z$ or $w$ is adjacent to $z$. Now we claim that
\begin{equation}\label{local}
                   \alpha(y,w)+\beta(y,z)\le 1 .
\end{equation}
Let $(y,w)\in R_i$ and $(y,z)\in R_j$. If $i=j$, the two proportions refer to disjoint subsets of the same $av_i$ pairs. This proves~\eqref{local} in this case, including $w=z$.
It remains to  consider $i\ne j$. Then $w$ and $z$ are adjacent by assumption. For any $x\in V$, consider the edges between $R_i(x)$ and $R_j(x)$. Each $u\in R_i(x)$ has
\[
 |R_j(x)\cap N(u)|=\sum_{\ell\in I_G}p_{j\ell}^i=:c
\]
neighbours in $R_j(x)$, since $(x,u)\in R_i$ and a neighbour $z'$ in $R_j(x)$ has $(z',u)\in R_\ell$ for exactly one $\ell\in I_G$. Similarly, each vertex of $R_j(x)$ has $c'=\sum_{\ell\in I_G}p_{i\ell}^j$ neighbours in $R_i(x)$. These numbers are independent of $x$. Taking $x=y$ and using the edge $wz$ gives $c,c'>0$. Counting the  edges between $R_i(x)$ and $R_j(x)$ in two ways, we have
\[
                             cv_i=c'v_j .
\]
Now take $x\in A$. Among edges between $R_i(x)$ and $R_j(x)$, exactly $c|R_i(x)\cap A|$ have their $R_i(x)$-end in $A$. Exactly $c'|R_j(x)\cap B|$ have their $R_j(x)$-end in $B$. No edge is counted twice, because there is no edge between $A$ and $B$. Hence
\[
  c|R_i(x)\cap A|+c'|R_j(x)\cap B|\le cv_i .
\]
Dividing by $cv_i=c'v_j$ gives
\[
     \frac{|R_i(x)\cap A|}{v_i}+\frac{|R_j(x)\cap B|}{v_j}\le1 .
\]
Averaging over $x\in A$ and using~\eqref{alpha} and~\eqref{beta} proves~\eqref{local}.

Now we  use~\eqref{local} to construct new cuts. We keep a prescribed vertex of $B$ on one side and all of $A$ on the other. This ensures that both sides are nonempty.

Choose a positive integer $L$ divisible by each of $av_0,\ldots,av_m$. By~\eqref{alpha} and~\eqref{beta}, all the numbers $L\alpha_i$ and $L\beta_i$ are integers between $0$ and $L$. Fix $y\in B$. For $r=1,\ldots,L$, set
\begin{align*}
 U_r&=\{w\in B:L\alpha(y,w)\ge r\},\\
 W_r&=A\cup\{z\in V\setminus A:L\beta(y,z)\ge L+1-r\}.
\end{align*}
We have $y\in U_r$ by~\eqref{special} and $A\subseteq W_r$ by definition. Every vertex of $U_r$ belongs to $B$ and hence lies outside $A$ and has no neighbour in $A$. If $w\in U_r$ and $z\in W_r\setminus A$, then
\[
           L\alpha(y,w)+L\beta(y,z)\ge r+(L+1-r)=L+1 .
\]
By~\eqref{local}, $w$ and $z$ are distinct and nonadjacent. Thus $U_r$ and $W_r$ are disjoint, nonempty and have no edges between them. Thus, their complement
\[
                         S_r(y)=V\setminus(U_r\cup W_r)
\]
is a vertex cut of $G$.  By the definition of $\kappa$,
\begin{equation}\label{min}
                |S_r(y)|=n-|U_r|-|W_r|\ge\kappa .
\end{equation}

Now we show $|S_L(y)|\ge d$.  For every $z\in N(y)$ we have $\alpha(y,z)<1$ by~\eqref{special}. Thus $z\notin U_L$. Also $z\notin W_L$, since $y\in U_L$ and no edge joins the two sets. Hence
\begin{equation}\label{top}
                  N(y)\subseteq S_L(y),\qquad |S_L(y)|\ge d .
\end{equation}
Thus, $y$ is isolated in $G-S_L(y)$, even if $U_L$ contains other vertices.

We count each pair $(y,r)$ separately, even when two pairs give the same cut. First fix $y\in B$. For fixed $w\in B$ the indices $r$ with $w\in U_r$ are the first $L\alpha(y,w)$ indices. For fixed $z\notin A$ the indices with $z\in W_r$ are the last $L\beta(y,z)$ indices. These statements include the cases in which the number of indices is zero or $L$. Each vertex of $A$ belongs to every $W_r$. Therefore
\begin{align*}
 \frac1L\sum_{r=1}^L |U_r|&=\sum_{w\in B}\alpha(y,w),\\
 \frac1L\sum_{r=1}^L |W_r|&=a+\sum_{z\notin A}\beta(y,z)
                 =a+b-\sum_{z\in A}\beta(y,z),
\end{align*}
where we used~\eqref{sum}. Substituting in~\eqref{min} and using $n-a-b=\kappa$ gives
\begin{equation}\label{row}
 \frac1L\sum_{r=1}^L |S_r(y)|
   =\kappa-\sum_{w\in B}\alpha(y,w)+\sum_{z\in A}\beta(y,z).
\end{equation}

To average over $y\in B$, denote the numbers of ordered pairs in the three relevant parts of $R_i$ by
\[
  a_i=|R_i\cap(A\times A)|,\qquad
  b_i=|R_i\cap(B\times B)|,\qquad
  c_i=|R_i\cap(A\times B)|.
\]
Transposition sends the pairs of $R_i$ in $B\times A$ to the pairs of $R_{i^*}$ in $A\times B$. Hence
\[
                   |R_i\cap(B\times A)|=c_{i^*}.
\]
Thus, $b_i$ pairs of colour $i$ contribute to the first double sum below and $c_{i^*}$ to the second. Using~\eqref{alpha} and~\eqref{beta} we obtain
\begin{align*}
 \sum_{y\in B}\sum_{w\in B}\alpha(y,w)
     &=\sum_{i=0}^m b_i\alpha_i=\frac1a\sum_{i=0}^m\frac{a_i b_i}{v_i},\\
 \sum_{y\in B}\sum_{z\in A}\beta(y,z)
     &=\sum_{i=0}^m c_{i^*}\beta_i=\frac1a\sum_{i=0}^m\frac{c_i c_{i^*}}{v_i}.
\end{align*}
Summing~\eqref{row} over $y\in B$ and dividing by $b$ gives
\begin{equation}\label{mean}
 \frac1{bL}\sum_{y\in B}\sum_{r=1}^L |S_r(y)|
   =\kappa-\frac1{ab}\sum_{i=0}^m\frac{a_i b_i-c_i c_{i^*}}{v_i}.
\end{equation}

Now we show that the sum subtracted in~\eqref{mean} is nonnegative.
For each $i$, let $D_i$ be the zero-one matrix of $R_i$, with rows and columns indexed by $V$. The axioms in Section~\ref{pairs} give
\[
  D_0=I,\qquad D_i\T=D_{i^*},\qquad D_iD_j=\sum_{h=0}^m p_{ij}^h D_h .
\]
Indeed, the $(x,w)$-entry of $D_iD_j$ counts the intermediate vertices in the definition of $p_{ij}^h$ when $(x,w)\in R_h$. The real span $\W$ of the $D_i$ is therefore a matrix algebra containing the identity and closed under transposition.

Define the inner product
$$\langle F,G\rangle=\tr(F\T G)=\sum_{x,z}F_{xz}G_{xz}$$
 for real matrices of the same size.  Write $\Pi$ for the orthogonal projection onto $\W$. The $D_i$ are orthogonal because their supports are disjoint, and $\langle D_i,D_i\rangle=nv_i$. Hence
\begin{equation}\label{project}
             \Pi(F)=\sum_{i=0}^m\frac{\langle F,D_i\rangle}{nv_i}D_i .
\end{equation}
Since transposition permutes the colours, we have $\Pi(F\T)=\Pi(F)\T$.

Let $u=\one_A$ and $v=\one_B$ be the indicator vectors of $A$ and $B$. We shall use the three matrices
\[
           P=\Pi(uu\T),\qquad Q=\Pi(uv\T),\qquad T=\Pi(vv\T).
\]
The two diagonal blocks in the following matrix are symmetric, but $Q$ need not be. We claim that
\begin{equation}\label{block}
       K=\begin{pmatrix}P&Q\\ Q\T&T\end{pmatrix}
             \quad\text{is positive semidefinite.}
\end{equation}

We point out  that~\eqref{block} follows from~\cite[Corollary~2.5]{BGSV}. For the sake of completeness of this paper, we give the short argument here. Consider the algebra $\mathcal D$ of all two-by-two block matrices with blocks in $\W$. It contains the identity of order $2n$. Since the inner product of two block matrices is the sum of the inner products of corresponding blocks, we can project onto $\mathcal D$ by  applying $\Pi$ to each block separately. In particular, if $\xi=\binom{u}{v}$, then the projection of $\xi\xi\T$ onto $\mathcal D$ is exactly $K$.

If the real symmetric matrix $K$ had a negative eigenvalue, let $E$ be the orthogonal projection onto the sum of its negative eigenspaces. Choose a real polynomial taking the value one at each distinct negative eigenvalue of $K$ and zero at each other eigenvalue. Such a polynomial exists by interpolation on this finite set. Clearly, its value at $K$ is $E$. Thus, $E\in\mathcal D$. Recall that $\xi\xi\T-K$ is orthogonal to $\mathcal D$ (see the above). Hence,
$\langle E,\xi\xi\T-K\rangle=0$. It follows that
\[
        0>\tr(EK)=\langle E,K\rangle
         =\langle E,\xi\xi\T\rangle=\|E\xi\|^2\ge0,
\]
where the strict inequality holds because $\tr(EK)$ is the sum of the negative eigenvalues with multiplicity. This proves~\eqref{block}.

To complete the proof, we evaluate the quadratic form of $K$ at $\eta=\binom{v}{-u}$. For any vectors $x,z$, we have $\langle xz\T,D_i\rangle=x\T D_i z$. In particular,
\[
  u\T D_i u=a_i,\qquad v\T D_i v=b_i,\qquad
  u\T D_i v=c_i,\qquad v\T D_i u=c_{i^*}.
\]
Using equation~\eqref{project}, we have
\begin{align*}
 v\T P v&=\sum_{i=0}^m\frac{a_i}{nv_i}v\T D_i v
          =\frac1n\sum_{i=0}^m\frac{a_i b_i}{v_i}=u\T T u,\\
 v\T Q u&=\sum_{i=0}^m\frac{c_i}{nv_i}v\T D_i u
          =\frac1n\sum_{i=0}^m\frac{c_i c_{i^*}}{v_i}.
\end{align*}
The two off-diagonal terms are equal since $u\T Q\T v=v\T Q u$. Consequently,
\begin{equation}\label{sign}
    0\le \eta\T K\eta=v\T P v+u\T T u-2v\T Q u
            =\frac{2}{n}\sum_{i=0}^m\frac{a_i b_i-c_i c_{i^*}}{v_i}.
\end{equation}
Combining~\eqref{mean} and~\eqref{sign} with the minimality bound~\eqref{min}, we have
\[
  \kappa\le\frac{1}{bL}\sum_{y\in B}\sum_{r=1}^L |S_r(y)|
           =\kappa-\frac{n}{2ab}\,\eta\T K\eta\le\kappa .
\]
Recall that $|S_r(y)|\geq\kappa$ for any $1\leq r\leq L$. Thus, each of the $bL$ cuts is minimum. In particular, for any $y\in B$, equations~\eqref{top} and~\eqref{upper} give
\[
                    d\le |S_L(y)|=\kappa\le d.
\]
Hence, $\kappa= d $. This completes the proof of Theorem~\ref{main}.\hfill$\square$

\section*{Acknowledgements}

This work is supported by the National Natural Science Foundation of China (No.12301448, 12301449) and the Scientific Innovation Project for Young Scientists in Shandong Provincial Universities (No.2024KJG014).

\section*{Data availability}

No data were used for the research described in this article.

\section*{Declaration on the Use of AI}
We used the OpenAI Codex (GPT-6)  for  proofreading, calculation checking, grammar checking, and language polishing.  The authors take full
responsibility for the correctness and originality of the paper.


\begin{thebibliography}{99}
\small\setlength{\itemsep}{2pt}
\bibitem{BGSV} C. Bachoc, D. C. Gijswijt, A. Schrijver and F. Vallentin, Invariant semidefinite programs, in M. F. Anjos and J. B. Lasserre (eds.), \emph{Handbook on Semidefinite, Conic and Polynomial Optimization}, Springer, 2012, 219--269. 
\bibitem{Brouwer} A. E. Brouwer, Spectrum and connectivity of graphs, \emph{CWI Quarterly} \textbf{9} (1996), 37--40.
\bibitem{BK} A. E. Brouwer and J. H. Koolen, The vertex-connectivity of a distance-regular graph, \emph{European J. Combin.} \textbf{30} (2009), 668--673. 
\bibitem{BM} A. E. Brouwer and D. M. Mesner, The connectivity of strongly regular graphs, \emph{European J. Combin.} \textbf{6} (1985), 215--216. 
\bibitem{EP} S. A. Evdokimov and I. N. Ponomarenko, On the vertex connectivity of a relation in an association scheme, \emph{Zap. Nauchn. Sem. POMI} \textbf{316} (2004), 55--62. English translation, \emph{J. Math. Sci. (N.Y.)} \textbf{134} (2006), 2354--2357. 
\bibitem{Godsil} C. D. Godsil, Equiarboreal graphs, \emph{Combinatorica} \textbf{1} (1981), 163--167. 
\bibitem{Hanaki} A. Hanaki, Representations of finite association schemes, \emph{European J. Combin.} \textbf{30} (2009), 1477--1496. 
\bibitem{KN} S. Kiefer and D. Neuen, The power of the Weisfeiler--Leman algorithm to decompose graphs, \emph{SIAM J. Discrete Math.} \textbf{36} (2022), 252--298. 
\bibitem{KM} B. G. Kodalen and W. J. Martin, On the connectivity of graphs in association schemes, \emph{Electron. J. Combin.} \textbf{24} (2017), no.~4, Paper P4.39. 
\bibitem{Mader} W. Mader, \"Uber den Zusammenhang symmetrischer Graphen, \emph{Arch. Math.} \textbf{21} (1970), 331--336. 
\bibitem{McG} M. McGinnis, Combinatorial and spectral properties of graphs and association schemes, Ph.D. dissertation, University of Delaware, 2018.
\bibitem{SYX} W. Sun, Y. Yang and S.-J. Xu, A solution to Godsil's conjecture on the edge-connectivity of graphs in association schemes, preprint, 2025. \ax{2512.22977}.
\bibitem{Watkins} M. E. Watkins, Connectivity of transitive graphs, \emph{J. Combin. Theory} \textbf{8} (1970), 23--29. 
\end{thebibliography}
\end{document}